\documentclass[a4paper,10pt]{amsart}
\usepackage{amsmath,amssymb,amsthm}
\usepackage[hidelinks]{hyperref}
\title[Existence of complex Hadamard matrices in dimension 17]{Existence of continuous families of complex Hadamard matrices in dimension 17}
\author{Ferenc Sz\"oll\H{o}si}
\address{F.~Sz.: Interdisciplinary Department of Science and Engineering, Shimane University, 1060
Nishikawatsu-cho, Matsue, Shimane 690-8504, Japan}
\email{szollosi@riko.shimane-u.ac.jp}
\date{December 10, 2026. Preprint}
\theoremstyle{theorem}
\newtheorem{theorem}{Theorem}
\newtheorem{lemma}{Lemma}
\newtheorem{corollary}{Corollary}
\newtheorem{proposition}{Proposition}
\theoremstyle{definition}
\newtheorem{rem}{Remark}
\begin{document}
\begin{abstract}
One proves the existence of continuous families of complex Hadamard matrices of order $17$, for the first time in a prime dimension congruent to $5$ modulo $6$. This result implies the existence in the corresponding matrix algebra $M_{17}(\mathbb{C})$ of uncountably many pairwise non isomorphic orthogonal pairs of maximal abelian $\ast$-subalgebras in the sense of S. Popa.
\end{abstract}
\maketitle
\emph{``In the Library of Babel, one found a thesis containing a construction\footnote{Adaptation of Frank Calegari's thoughts on AI driven research, who cites Daniel Litt.} and took it off the shelf. Now that we have the thesis, we can all try to read it.''}
\section{Introduction}\label{sec1}
A complex Hadamard matrix $H\in M_n(\mathbb{C})$ is a square matrix of order $n$, satisfying $HH^\ast=n I$, and $|H_{i,j}|=1$ for every $i,j\in\{1,2,\dots, n\}$. In other words, the rows of $H$ are pairwise complex orthogonal with respect to the standard inner product of $\mathbb{C}^n$. The rescaled Fourier matrix $F_n$, and various generalized Kronecker products of it are canonical examples, leading to smooth families of complex Hadamard matrices of composite orders \cite{TZ}. Two complex Hadamard matrices are equivalent \cite{PAT}, if one can be transformed into the other by permuting its rows and columns, and multiplying its rows and columns by complex numbers of modulus $1$.

One application of complex Hadamard matrices is in operator theory \cite{TBAN}, \cite{RN}. Let $\Delta\subset M_n(\mathbb{C})$ be the algebra of diagonal matrices. It is easy to see that this is a maximal abelian $\ast$-subalgebra (MASA). Hence, a pair of MASAs of $M_n(\mathbb{C})$ is of the form $(\Delta, U\Delta U^\ast)$, where the transition matrix $U$ is unitary. If, in addition, $|U_{i,j}|=1/\sqrt{n}$ for every $i,j\in\{1,2,\dots,n\}$, then we have an orthogonal pair \cite{POPA}. A pair of orthogonal MASAs is standard, if it is isomorphic to $(\Delta,F_n \Delta F_n^\ast/n)$. When $n$ is composite, due to the abundance of complex Hadamard matrices, there exists uncountably many pairwise non isomorphic pairs of orthogonal MASAs. For prime orders $n\in\{2,3,5\}$ every pair is standard, the case $n=5$ being a nontrivial result of Haagerup \cite{UH}. For every prime $n\geq 7$, de la Harpe and Jones \cite{DJ}, and Munemasa and Watatani \cite{MW} constructed nonstandard pairs for $n\equiv 1\ (\mathrm{mod}\ 4)$ and $n\equiv 3\ (\mathrm{mod}\ 4)$, respectively. In \cite{POPA}, Popa conjectured that there exists only finitely many orthogonal pairs of MASAs for prime orders $n$.

Rather surprisingly, in 1997 Mihai Petrescu \cite{MP} proved the existence of continuous families of complex Hadamard matrices of prime dimensions $n\in\{7,13,19,31\}$, each coming from the following otherworldly matrix template (hereafter called Petrescu's array) of order $n=6q+1$:
\[\mathcal{P}_{n}^{(1)}(\alpha)=\left[\begin{array}{ccc}
2V\otimes p_1+2\mathbf{i}W\otimes p_{-1} & 2\alpha X\otimes p_{-1} & T_1\otimes e_2\\
2\overline{\alpha}\overline{X}\otimes p_{-1} & 2\overline{V}\otimes p_1+2\mathbf{i}\overline{W}\otimes p_{-1} & T_2\otimes e_2\\
T_1^\ast \otimes e_2^T & T_2^\ast\otimes e_2^T & D
\end{array}\right], |\alpha|=1,
 \]
where $\textbf{i}$ is the complex imaginary unit, $e_i\in\mathbb{C}^i$ is the constant $1$ column vector, $p_1=\left[\begin{smallmatrix}1&1\\ 1&1\end{smallmatrix}\right]/2, p_{-1}=\left[\begin{smallmatrix}1&-1\\ -1&1\end{smallmatrix}\right]/2\in M_2(\mathbb{C})$ are mutually orthogonal projections, $T_1$, $T_2$ are $q\times (2q+1)$ disjoint blocks of some complex Hadamard matrix $K=\left[\begin{smallmatrix} T_1\\ T_2\\ e_{2q+1}^T\end{smallmatrix}\right]\in M_{2q+1}(\mathbb{C})$, and the matrices $V,W,X\in M_q(\mathbb{C})$, $D\in M_{2q+1}(\mathbb{C})$ are to be determined. Petrescu observed that when $2q+1$ is a prime power, then the Fourier matrix $F_{2q+1}$ has a natural block partition into highly symmetric blocks $T_1$ and $T_2$, hence the starting-point of his construction is the search for a compatible matrix $D$. Once the border of $\mathcal{P}_n^{(1)}(\alpha)$ is fixed, then the arising orthogonality equations involving the remaining matrices $V$, $W$, and $X$ have sufficiently reduced complexity which can be solved by sophisticated numerical methods. At the end of the construction, $\alpha$ remains a free parameter, and we have a continuous (at least) $1$-parameter family of complex Hadamard matrices. Nicoar\u{a} gave a conceptual proof of Petrescu's construction in the context of commuting squares 
\cite{J}, \cite[Theorem~3.2]{RN}. For a more in-depth background, further applications, and recent results we refer the reader to the manuscript \cite{RNB}.

In this paper we adapt this technique for $n=17$, a prime dimension of the form $n=6q+5$, where continuous families of complex Hadamard matrices had not been known earlier. In Section~\ref{sec2} we recall some basic theory \cite{MP}. In Section~\ref{sec3} we present Theorem~\ref{t1}, which is a self-contained combinatorial construction of a $4$-parameter family $A^{(4)}_{17A}$ of complex Hadamard matrices of order $17$. In Section~\ref{sec4} we present Theorem~\ref{t2}, a slightly more structured analytic construction of another family $A^{(4)}_{17B}$, which we believe has the potential to be generalized to higher dimensions. Finally, in Section~\ref{sec5} we highlight some applications to real Hadamard matrices \cite{recent}. In particular, we give a short proof to a powerful result of Miyamoto \cite{MIYA}.

Regarding other prime orders of the form $n\equiv 5\ (\mathrm{mod}\ 6)$, there are a number of isolated examples\footnote{See also the online Catalog at \href{https://matrix-toolbox.github.io/chm/}{\ttfamily https://matrix-toolbox.github.io/chm/}} for $n=11$, see e.g. \cite{TZ}, and very extensive numerical search suggests that there might be no continuous parametric family in that order. Indeed, it appears that all of the randomly generated numerical examples share only a handful of distinct Haagerup invariant sets \cite{UH}.
\section{A simplified, more general array}\label{sec2}
We consider the following simplified, yet in a certain sense more general array of order $n=2q+r$:
\begin{equation}\label{a17}
A_{n}=\left[\begin{array}{ccc}
X & Y & T\\
Y & X & T\\
T^\ast & T^\ast & D
\end{array}\right].
\end{equation}
Further, we assume that the rows of $T\in M_{q\times r}(\mathbb{C})$ are pairwise orthogonal, i.e., $TT^\ast=rI_q$, and $X,Y\in M_{q}(\mathbb{C})$, and $D\in M_{r}(\mathbb{C})$. Evidently, we have $r\geq q$.

For $q$ even, $r=q+1$, and $T$ having constant row sum $0$ gives Petrescu's array, without the additional block partitions within $X$ and $Y$. For this reason, we refer to complex Hadamard matrices of the form $A_n$ as Petrescu-type Hadamard matrices.

Another notable example of the form $A_6$ is Karlsson's essentially self-adjoint subfamily of complex Hadamard matrices of order $6$ in \cite{K62}. For examples of real Hadamard matrices, see Section~\ref{sec5}.
\begin{lemma}[cf.~\cite{MP}]\label{l1}
Assume that the complex unimodular matrix $A_{n}$ in \eqref{a17} contains a $q\times r$ orthogonal submatrix $T$. Then $A_{n}$ is a complex Hadamard matrix of order $n=2q+r$, if and only if
\begin{align}
\label{eq1}2T^\ast T+DD^\ast&=nI_r\\
\label{eq2}(X+Y)(X+Y)^\ast&=(n-2r)I_q\\
\label{eq3}(X-Y)(X-Y)^\ast&=nI_q\\
\label{eq4}(X+Y)T+TD^\ast&=0.
\end{align}
\end{lemma}
\begin{proof}
This follows from block orthogonality, by using that $TT^\ast=rI_q$.
\end{proof}
From equation \eqref{eq2}, we have $n-2r=2q-r\geq 0$. In particular, $q\leq r\leq 2q$.

We are primarily interested in deriving necessary conditions on the blocks of $A_n$. 
\begin{proposition}[cf.~\cite{MP}]\label{prop1}
There exists unimodular matrices $X$, $Y\in M_q(\mathbb{C})$ satisfying \eqref{eq4}, if and only if
\begin{align}
\label{xy}X+Y&=-\frac{1}{r}TD^\ast T^\ast\\
\label{absxy}|(TD^\ast T^\ast)_{ij}|&\leq 2r,\quad\text{for every $i,j\in\{1,2,\dots, q\}$}\\
\label{dkern}D^\ast(\ker T)&\subseteq \ker T.
\end{align}
\end{proposition}
\begin{proof}
Assume that \eqref{eq4} holds. Then multiplying it by $T^\ast$ on the right gives \eqref{xy}, and evidently \eqref{absxy}. Observe that for every $v\in\mathbb{C}^r$, we have $(I-\frac{1}{r}T^\ast T)v\in\ker T$. Plugging in \eqref{xy} into \eqref{eq4}, we have $-\frac{1}{r}TD^\ast T^\ast T+TD^\ast=TD^\ast (I-\frac{1}{r}T^\ast T)=0$. Since for any $v\in\ker T$, $(I-\frac{1}{r}T^\ast T)v=v$, we have $D^\ast v\in\ker T$. 

Conversely, suppose that \eqref{absxy} is satisfied. Then the matrices $X$ and $Y$ can be defined to satisfy \eqref{xy}. Finally, by \eqref{dkern}, $D^\ast(I-\frac{1}{r}T^\ast T)v\in\ker T$, equivalently $TD^\ast v-(\frac{1}{r}TD^\ast T^\ast) T v=0$ for every $v\in\mathbb{C}^r$. After substitution, we obtain \eqref{eq4}.
\end{proof}
\begin{rem}
In practice, for a given $T$ and $D$, condition \eqref{dkern} can be satisfied by ensuring that $TD^\ast b_i=0$ for a basis $\{b_i\}_{i=1}^{r-q}$ of $\ker T$.
\end{rem}
\begin{lemma}[cf.~\cite{MP}]
Assuming that $A_n$ is a complex Hadamard matrix, and hence, \eqref{eq1} holds, we have necessarily
\begin{equation}\label{ddast}
DD^\ast=D^\ast D.
\end{equation}
\end{lemma}
\begin{proof}
Since $A_n$ is a complex Hadamard matrix, so is $A_n^\ast$. Therefore $2T^\ast T + D^\ast D=nI_r$. Combining this with \eqref{eq1}, we get the result.
\end{proof}
Finally, we work out one possible decomposition of $X+Y$ when this sum is particularly simple, ignoring sign ambiguities \cite[Lemma~2.2]{SZOL}.
\begin{lemma}\label{lem3}
Let $X+Y=\Lambda P$, where $\Lambda$ is a diagonal matrix with $0<|\Lambda_{ii}|^2=n-2r<4$ for every $i\in\{1,2,\dots,q\}$, and $P\in M_q(\mathbb{C})$ is a permutation matrix. Then \eqref{eq2} holds, and a decomposition of $X+Y$ is:
\[X=\frac{\Lambda}{\sqrt{n-2r}}\left(\frac{\sqrt{n-2r}}{2}I_q+\frac{1}{2}\mathbf{i}Q\right)P,\qquad Y=\Lambda P-X,\]
where the phasing matrix $Q$ has entries $\sqrt{4-n+2r}$ on its main diagonal, $|Q_{ij}|=2$ for distinct $i,j\in\{1,2,\dots,q\}$, and $QQ^\ast=nI_q$. In particular, \eqref{eq3} holds.
\end{lemma}
\begin{proof}
Write $X-Y=\mathbf{i}\frac{\Lambda}{\sqrt{n-2r}}QP$ for some matrix $Q$. Since $(X+Y)P^T$ is diagonal, the off-diagonal entries of $(X-Y)P^T$ must have absolute value $2$. Hence $|Q_{ij}|=2$.

The diagonal entries of $(X+Y)P^T$, $\Lambda_{ii}$, can be uniquely decomposed into the sum of unimodular entries $x_i=\frac{\Lambda_{ii}}{2}\pm\mathbf{i}\frac{\Lambda_{ii}}{2|\Lambda_{ii}|}\sqrt{4-|\Lambda_{ii}|^2}$, and $y_i=\Lambda_{ii}-x_i$, $i\in\{1,2,\dots,q\}$. We choose the positive sign always, and therefore $((X-Y)P^T)_{ii}=x_i-y_i=\mathbf{i}\frac{\Lambda_{ii}}{|\Lambda_{ii}|}\sqrt{4-|\Lambda_{ii}|^2}$. Consequently $|Q_{ii}|=\sqrt{4-n+2r}$ as claimed.

Finally, $(X-Y)(X-Y)^\ast=\Lambda QQ^\ast\overline{\Lambda}/(n-2r)$, so in order to satisfy \eqref{eq3}, $(n-2r)QQ^\ast=n\overline{\Lambda}\Lambda$ must hold, which is equivalent to $QQ^\ast=nI_q$.
\end{proof}
Observe that if $Q_0\in M_q(\mathbb{C})$ is a suitable matrix in Lemma~\ref{lem3}, then so is $\mathrm{diag}(1,s_1,\dots,s_{q-1})Q_0\mathrm{diag}(1,\overline{s_1},\dots,\overline{s_{q-1}})$ for arbitrary complex unimodular phases $s_1,\dots,s_{q-1}$. It remains to establish the existence of such a matrix $Q_0$. It turns out, that when $q\equiv 1\ (\mathrm{mod}\ 4)$, then the core of a symmetric conference matrix \cite[p.~306]{CRC} of order $q+1$ is sufficient for our purposes.
\begin{proposition}[cf.~\mbox{\cite[Theorem~3.1]{EXOTIC}}]\label{prop2}
Let $0<n-2r<4$, let $q\geq 5$, and let $C\in M_{q+1}(\mathbb{C})$ be a symmetric conference matrix with $C_{ii}=0$ for every $i\in\{1,2,\dots,q+1\}$, and $C_{ij}=\pm1$ otherwise. Assume further that the first row and column of $C$ contains nonnegative entries. Let $Q_0\in M_{q}(\mathbb{C})$ be the lower right submatrix of $C$, whose entries $(0,1,-1)$ are replaced by $(\sqrt{4-n+2r},2\gamma,2\overline{\gamma})$, respectively, where $\gamma$ is a fixed complex unimodular number with real part
\[\Re[\gamma]=\frac{\sqrt{n}-\sqrt{4-n+2r}}{2(q-1)}.\]
Then $Q_0Q_0^\ast=nI_q$.
\end{proposition}
\begin{proof}
Since $n=2q+r\geq 2+r$, we have $\Re[\gamma]\geq 0$. Furthermore, $\Re[\gamma](\sqrt{n}+\sqrt{4-n+2r})=2$, hence $\Re[\gamma]=2/(\sqrt{n}+\sqrt{4-n+2r})<1$ for $n\geq4$, which holds since $q\geq 5$. Hence, $\gamma:=\Re[\gamma]+\mathbf{i}\sqrt{1-\Re[\gamma]^2}$ is a complex number of modulus $1$.

Let $C_0\in M_q(\mathbb{C})$ be the lower right submatrix of $C$. Since $CC^T=qI_{q+1}$, every orthogonality equation between distinct rows of $Q_0$ have the following form: $\sqrt{4-n+2r}\Re[\gamma]+(q-3)/2+(q-1)\Re[\gamma^2]/2=0$. Rewriting $\Re[\gamma^2]=2\Re[\gamma]^2-1$, we obtain $(q-1)\Re[\gamma]^2+\sqrt{4-n+2r}\Re[\gamma]-1=0$, which is the definition of $\Re[\gamma]$.

Finally, since the the norm square of a row of $Q_0$ is $4-n+2r+4(q-1)=n$, we have $Q_0Q_0^\ast =nI_q$ as claimed.
\end{proof}

In the following sections we consider the case $n=17$, and give two constructions of parametric families of complex Hadamard matrices.
\section{The combinatorial construction}\label{sec3}
Let us fix $n=2q+r=17$. The necessary condition $q\leq r\leq 2q$ implies that only $q=5$, and $r=7$ is admissible. Further, let $\omega$ be a complex $3$rd root of unity.

The first construction is combinatorial and roughly follows the approach outlined in \cite{BH19}, where a Petrescu-type Butson matrix $W_{19}$ using complex $6$th roots of unity was constructed (cf.~\cite[p.~301]{CRC}). Although it is known that a similar Butson matrix of order $17$ can not exist, it turns out that a suitable border formed by $T$ with a compatible corner $D$ can be constructed.

We search for $6$th root matrices $T$ and $D$ that satisfy \eqref{eq1}, and \eqref{ddast}. To make the search feasible, we make two assumptions: first, the matrix $T$ contains the constant $1$ row, so that its subsequent rows have row sum $0$. Secondly, we assume that the matrix $D$ has constant row and column sum $\sigma$, which by \eqref{eq1} must satisfy $|\sigma|^2=2q-r=3$. The discovery of $T$ and $D$ lead to the main result of this paper.
\begin{theorem}\label{t1}
Let $(s_1,s_2,s_3,s_4)\in\mathbb{C}^4$ be arbitrary unimodular phases. Then the following is a $4$-parameter family of complex Hadamard matrices of order $17$:
{\renewcommand{\arraystretch}{1.2}\[A^{(4)}_{17A}(s_1,s_2,s_3,s_4)=\left[\begin{array}{ccc}
\frac{\lambda}{2}P+\mathbf{i}\frac{\lambda}{2\sqrt3}QP & \frac{\lambda}{2}P-\mathbf{i}\frac{\lambda}{2\sqrt3}QP & T\\
\frac{\lambda}{2}P-\mathbf{i}\frac{\lambda}{2\sqrt3}QP & \frac{\lambda}{2}P+\mathbf{i}\frac{\lambda}{2\sqrt3}QP & T\\
T^\ast & T^\ast & D
\end{array}\right],
\]}
where $\lambda=-1+\omega$, $\gamma=\frac{\sqrt{17}-1}{8}+\mathbf{i}\frac{\sqrt{46+2\sqrt{17}}}{8}$, $Q_0=\mathrm{circ}(1,2\gamma,2\overline{\gamma},2\overline{\gamma},2\gamma)$,
{\renewcommand{\arraystretch}{0.9}\setlength{\arraycolsep}{2pt}\[\log T=\frac{2\pi\mathbf{i}}{6}\left[\begin{array}{ccccccc}
0 & 0 & 0 & 0 & 0 & 0 & 0\\
0 & 0 & 0 & 3 & 4 & 2 & 3\\
0 & 1 & 3 & 3 & 3 & 5 & 0\\
1 & 3 & 0 & 1 & 3 & 5 & 4\\
3 & 0 & 1 & 5 & 3 & 5 & 2\\
\end{array}\right], \log D=\frac{2\pi\mathbf{i}}{6}\left[\begin{array}{ccccccc}
0 & 0 & 2 & 0 & 4 & 3 & 1\\
2 & 0 & 0 & 2 & 0 & 5 & 3\\
0 & 2 & 0 & 4 & 2 & 1 & 5\\
0 & 4 & 2 & 2 & 0 & 5 & 1\\
2 & 0 & 4 & 0 & 1 & 2 & 5\\
3 & 1 & 5 & 1 & 4 & 1 & 0\\
5 & 3 & 1 & 5 & 1 & 0 & 2\end{array}\right], P=\left[\begin{array}{ccccc}
1 & 0 & 0 & 0 & 0\\
0 & 1 & 0 & 0 & 0\\
0 & 0 & 0 & 1 & 0\\
0 & 0 & 0 & 0 & 1\\
0 & 0 & 1 & 0 & 0
\end{array}\right],\]}
and $Q=\mathrm{diag}(1,s_1,s_2,s_3,s_4)Q_0\mathrm{diag}(1,\overline{s_1},\overline{s_2},\overline{s_3},\overline{s_4})$.
\end{theorem}
\begin{proof}
The matrices $T$ and $D$ can be recovered from their logarithmic form after entrywise exponentiation. By construction, they satisfy \eqref{eq1}, and \eqref{xy} becomes $X+Y=\lambda P$, $|\lambda|^2=3<4$. Therefore \eqref{eq2} holds. The sum of $X+Y$ can be substituted into \eqref{eq4} to see that it also holds. Furthermore, using Lemma~\ref{lem3}, we can reconstruct $X$ and $Y$ using a suitable phasing matrix $Q_0$. Since $q=5$, $Q_0$ may be constructed from a symmetric conference matrix of order $6$ through Proposition~\ref{prop2}. In particular, \eqref{eq3} holds, and we are done.
\end{proof}
We remark that since the formulae in Theorem~\ref{t1} are all explicit, direct verification of $A_{17A}A_{17A}^\ast=17I_{17}$ and $|(A_{17A})_{ij}|=1$ is also possible, using $\overline{s_k}=1/s_k$. 
\begin{rem}
The matrix $T$ in Theorem~\ref{t1} is equivalent to $5$ suitably chosen rows of Petrescu's matrix $\mathcal{P}_7^{(1)}(1)$ (or its complex conjugate).
\end{rem}
\section{The analytic construction}\label{sec4}
The second construction is analytic, as the matrix $T$ is composed of certain rows of the Fourier matrix $F_7$, for which there exists a compatible circulant matrix $D$. On the one hand, this shows more structure compared to the ad-hoc $6$th root blocks exhibited in Theorem~\ref{t1}. On the other hand, as the entries of the matrix $D$ are described by roots of degree $30$ irreducible polynomials, the verification of this result is more involved. Using Haagerup's invariant set \cite{UH}, it can be seen that for generic parameter values the two families give rise to inequivalent matrices.

For convenience, we record the following standard fact from linear algebra.
\begin{lemma}\label{l2}
Let $M=\mathrm{circ}(m_0,m_1,\dots,m_{n-1})\in M_n(\mathbb{C})$ be a circulant matrix, and let $\zeta_n$ be a primitive $n$th root of unity. The eigenvectors of $M$ are precisely the columns of the Fourier matrix $F_n$, where for $j\in\{0,1,\dots,n-1\}$ the eigenvector $f_j=[1,\zeta_n^j,\zeta_n^{2j},\dots,\zeta_n^{(n-1)j}]^T\in\mathbb{C}^n$ has the corresponding eigenvalue $\lambda_j=\sum_{k=0}^{n-1}m_k\zeta_n^{-jk}$. In particular, if $n$ is odd and $M$ is symmetric, then $f_j$ and $\overline{f_j}$ have the same eigenvalue
\begin{equation}\label{eq8}
\lambda_j=m_0+\sum_{k=1}^{(n-1)/2}m_k(\zeta_n^{jk}+\zeta_n^{-jk}).
\end{equation}
\end{lemma}
Let $\zeta_7$ be a primitive complex $7$th root of unity. First, we specify the block $T$ as follows. Let $\mathcal{I}:=\{0,2,3,4,5\}$ be an index set, and let $T$ consists of the five rows of $F_7$ specified by $\mathcal{I}$, namely $T_{ij}=\zeta_7^{i j}$, where $i\in\mathcal{I}$ and $j\in\{0,1,2,3,4,5,6\}$. In other words, $T$ is created by removing a pair of complex conjugate rows from $F_7$.

Petrescu writes in \cite[Section~3.1]{MP}, that ``the most difficult part of the construction is finding the matrix $D$'', and proceeds by assuming that $D$ is circulant or back circulant. Indeed, this is quite a natural assumption given the structure of $T$, and we expect that conditions \eqref{eq1} and \eqref{absxy} will simplify considerably. In addition, \eqref{ddast} holds automatically since circulant matrices commute. In what follows we assume that $D$ is a symmetric circulant matrix.
\begin{lemma}\label{l3}
Let $D\in M_7(\mathbb{C})$ be a unimodular, symmetric, circulant matrix satisfying \eqref{eq1}. For $j\in\{0,1,\dots,6\}$ let $\lambda_j$ denote its eigenvalue corresponding to the $j$th column $f_j$ of the Fourier matrix $F_7$, and let $\mathcal{I}=\{0,2,3,4,5\}$ as before. Then, we have:
\begin{equation}\label{lambdaabs}
|\lambda_j|^2=\begin{cases}
17,& \text{if $j\notin \mathcal{I}$}\\
3,& \text{if $j\in \mathcal{I}$}.
\end{cases}
\end{equation}
\end{lemma}
\begin{proof}
Observe that $T^\ast T\overline{f_j}=0$ for $j\notin\mathcal{I}$, and $7\overline{f_j}$ otherwise. Therefore multiplying equation \eqref{eq1} by $\overline{f_j}$ for $j\in\{1,6\}$, we obtain $DD^\ast \overline{f_j}=17\overline{f_j}$, which reduces to $D\overline{Df_j}=17\overline{f_j}$, equivalently $\overline{\lambda_j}D\overline{f_j}=17\overline{f_j}$. By formula \eqref{eq8}, we have $|\lambda_j|^2=17$.

Repeating the same calculation for $j\in \mathcal{I}$, we have: $14\overline{f_j}+DD^\ast \overline{f_j}=17\overline{f_j}$, which gives $|\lambda_j|^2=3$.
\end{proof}
Let $\Lambda:=-\operatorname{diag}(\overline{\lambda_0},\overline{\lambda_2},\overline{\lambda_3},\overline{\lambda_4},\overline{\lambda_5})\in M_5(\mathbb{C})$ denote the diagonal matrix, created from the eigenvalues of $D$ of absolute value $\sqrt{3}$.
\begin{corollary}\label{c2}
Let $D\in M_7(\mathbb{C})$ be a unimodular, symmetric, circulant matrix satisfying \eqref{eq1}. Then, we have $D T^\ast =-T^\ast \overline{\Lambda}$. In particular, $X+Y=\Lambda$ and therefore \eqref{eq2} and \eqref{eq4} are satisfied.
\end{corollary}
\begin{proof}
Let $f_j$ be an eigenvector of $D$ for $j\in \mathcal{I}$. Then, by formula \eqref{eq8}, we have $D\overline{f_j}=\lambda_j \overline{f_j}$, hence $DT^\ast = T^\ast(-\overline{\Lambda})$. Taking adjoints, we have $TD^\ast = -\Lambda T$. On the one hand, this immediately shows \eqref{dkern}, since $TD^\ast\overline{f_1}=-\Lambda T\overline{f_1}=0$, and similarly for $\overline{f_6}$. On the other hand, multiplication by $T^\ast$ yields $-TD^\ast T^\ast/7=\Lambda$. By \eqref{xy}, we have $X+Y=\Lambda$, which clearly satisfies \eqref{eq2}. Furthermore, by \eqref{lambdaabs} we have \eqref{absxy}, therefore using Proposition~\ref{prop1}, \eqref{eq4} is satisfied.
\end{proof}
From here, the construction can be completed through Lemma~\ref{lem3} as before. Thus, it remains to find the matrix $D$. 

Here we assume, that $D=\mathrm{circ}(1,a,b,c,c,b,a)$ is a circulant matrix of type index $3$ (cf.~\cite{BJ}), satisfying \eqref{eq1}. Then, using formula \eqref{eq8}, the absolute values of the eigenvalues of $D$ can be calculated from Lemma~\ref{l2}, which must match those shown in Lemma~\ref{l3}. Therefore, the following system of equations must be satisfied:
\begin{equation}\label{system1}
\left. \begin{aligned} 
|a|=|b|=|c|&=1\\
|1+2a+2b+2c|^2&=3\\
|1+(\zeta_7+\zeta_7^6)a+(\zeta_7^2+\zeta_7^5)b+(\zeta_7^3+\zeta_7^4)c|^2&=17\\
|1+(\zeta_7+\zeta_7^6)c+(\zeta_7^2+\zeta_7^5)a+(\zeta_7^3+\zeta_7^4)b|^2&=3\\
|1+(\zeta_7+\zeta_7^6)b+(\zeta_7^2+\zeta_7^5)c+(\zeta_7^3+\zeta_7^4)a|^2&=3.\\
\end{aligned}
\right\}
\end{equation}
While sophisticated numerical methods can treat this system and certify that solutions do exist, we approach the problem of ``solving'' this system algebraically. In order to do this, we first create a derived polynomial system over $\mathbb{Q}$, and then we compute a lexicographic Gr\"obner basis using the magma software package \cite{magma}.

Let us use the following shorthand notation to describe the eigenvalues of $D$:
\[L(z_1,z_2,z_3,z_4,z_5):=z_1+(z_5+z_5^6)z_2+(z_5^2+z_5^5)z_3+(z_5^3+z_5^4)z_4.\]
\begin{lemma}
Every complex unimodular solution $(a_0,b_0,c_0)\in\mathbb{C}^3$ of the system \eqref{system1} can be recovered from the solutions of the following polynomial system with rational coefficients in the complex variables $(a,b,c,z,u)\in\mathbb{C}^5$:
\begin{equation}\label{system2}
\left. \begin{aligned} 
L(1,a,b,c,1)L(abc,bc,ac,ab,1)&=3abc\\
L(1,a,b,c,z)L(abc,bc,ac,ab,z)&=17abc\\
L(1,c,a,b,z)L(abc,ab,bc,ac,z)&=3abc\\
L(1,b,c,a,z)L(abc,ac,ab,bc,z)&=3abc\\
1+z+z^2+z^3+z^4+z^5+z^6&=0\\
uabc&=1.
\end{aligned}
\right\}
\end{equation}
\end{lemma}
\begin{proof}
Assume that the system of equations \eqref{system1} has a complex unimodular solution $(a_0,b_0,c_0)\in\mathbb{C}^3$. Then clearly, there exists $u_0\in\mathbb{C}$, namely, $u_0:=1/(a_0b_0c_0)$, such that $u_0a_0b_0c_0=1$. Since $|a_0|^2=1$, we have $\overline{a_0}=1/a_0$, and similarly for $b_0$ and $c_0$, hence complex conjugation in the system \eqref{system1} can be replaced after multiplying the equations by $a_0b_0c_0\neq 0$. In particular, $(a_0,b_0,c_0,\zeta_7,1/(a_0b_0c_0))$ is a solution of the polynomial system \eqref{system2}.
\end{proof}
The main point in passing from \eqref{system1} to \eqref{system2} is that the existence of solutions of the latter polynomial system can be decided by computing a degree reverse lexicographic reduced Gr\"obner basis. Indeed, using a convenient computer algebra system, one finds that the system \eqref{system2} has exactly $120$ complex solutions. Furthermore, $a$, $b$, and $c$ are all unimodular roots of the same irreducible, self-inversive polynomial \cite{LAKATOS} of degree $60$:
\[g(t)=t^{60}-18t^{59}-257t^{58}+\dots+844589053697t^{30}+\dots -18t+1.\]
Since $t_0$ and $1/t_0$ are the roots of $g(t)$ at the same time, we may consider the usual substitution $\varrho:=t+1/t$ in $t^{-30}g(t)$, obtaining (cf.~the Appendix):
\begin{equation}\label{hr}
h(\varrho)=\varrho^{30}-18\varrho^{29}-287\varrho^{28}+\dots +36785799514176\varrho+4736200639673.
\end{equation}
Thus, the unimodular roots of $g$ will correspond to those real roots of $h(2\varrho)$, which satisfy $\varrho\in [-1,1]$. Only six roots meet this condition, and we denote them by $\varrho_i$, $i\in\{1,2,3,4,5,6\}$ in ascending order, which are given approximately as follows:
\[\varrho_i\in \{-0.9995629,-0.9807909,-0.8167563,-0.0780217,0.4406809,0.9674170\}.\]
Then, one unimodular solution to the system \eqref{system2} is given by $(a,b,c,\zeta_7,\overline{abc})$, where
\begin{equation}\label{abc}
a=\varrho_6-\mathbf{i}\sqrt{1-\varrho_6^2},\quad b=\varrho_4+\mathbf{i}\sqrt{1-\varrho_4^2},\quad c=\varrho_1+\mathbf{i}\sqrt{1-\varrho_1^2}.
\end{equation}
The triple $(a,b,c)$ is in fact a solution to \eqref{system1}. We have the following theorem.
\begin{theorem}\label{t2}
Let $(s_1,s_2,s_3,s_4)\in\mathbb{C}^4$ be arbitrary unimodular phases. Then the following is a $4$-parameter family of complex Hadamard matrices of order $17$:
{\renewcommand{\arraystretch}{1.2}\[A_{17B}^{(4)}(s_1,s_2,s_3,s_4)=\left[\begin{array}{ccc}
\frac{1}{2}\Lambda+\mathbf{i}\frac{1}{2\sqrt3} \Lambda Q & \frac{1}{2}\Lambda-\mathbf{i}\frac{1}{2\sqrt3} \Lambda Q & T\\
\frac{1}{2}\Lambda-\mathbf{i}\frac{1}{2\sqrt3} \Lambda Q & \frac{1}{2}\Lambda+\mathbf{i}\frac{1}{2\sqrt3}\Lambda Q & T\\
T^\ast & T^\ast & D
\end{array}\right],
\]}
where $a$, $b$, and $c$ are given by \eqref{abc}, $\gamma=\frac{\sqrt{17}-1}{8}+\mathbf{i}\frac{\sqrt{46+2\sqrt{17}}}{8}$, 
{\renewcommand{\arraystretch}{0.9}\setlength{\arraycolsep}{2pt}\[\log T=\frac{2\pi\mathbf{i}}{7}\left[\begin{array}{ccccccc}
 0 & 0 & 0 & 0 & 0 & 0 & 0 \\
 0 & 2 & 4 & 6 & 1 & 3 & 5 \\
 0 & 3 & 6 & 2 & 5 & 1 & 4 \\
 0 & 4 & 1 & 5 & 2 & 6 & 3 \\
 0 & 5 & 3 & 1 & 6 & 4 & 2 \\
\end{array}
\right],\quad D=\operatorname{circ}(1,a,b,c,c,b,a),\quad \Lambda=-\frac{1}{7}TD^\ast T^\ast,\]}
$Q_0=\mathrm{circ}(1,2\gamma,2\overline{\gamma},2\overline{\gamma},2\gamma)$, and $Q=\mathrm{diag}(1,s_1,s_2,s_3,s_4)Q_0\mathrm{diag}(1,\overline{s_1},\overline{s_2},\overline{s_3},\overline{s_4})$.
\end{theorem}
\begin{proof}[Proof of Theorem~\ref{t2}]
The entries of $D$ are unimodular, and its eigenvalues satisfy \eqref{lambdaabs} by construction. Therefore the matrix $T$ and $D$ are compatible, since evaluating $2T^\ast T+DD^\ast$ on a basis, namely on the column vectors of the Fourier matrix $F_7$, we obtain $(2T^\ast T+DD^\ast)\overline{f_j}=17\overline{f_j}$, for every $j\in\{0,1,\dots,6\}$. Hence \eqref{eq1} holds.

The matrix $\Lambda$ is diagonal with $|\Lambda_{ii}|^2=3$ for every $i\in\{1,\dots,5\}$, hence \eqref{eq2} holds. Using Lemma~\ref{lem3}, we can reconstruct $X$ and $Y$, via the same phasing matrix $Q$ as previously. Therefore \eqref{eq3} holds. Finally, \eqref{eq4} holds by Corollary~\ref{c2}.
\end{proof}
\section{Miyamoto's construction revisited}\label{sec5}
While Petrescu's array $\mathcal{P}_n^{(1)}(\alpha)$ has odd order by construction, our modified version \eqref{a17} no longer has this limitation, and therefore  it may be applicable to the construction of real Hadamard matrices \cite[p.~273]{CRC}. To illustrate this, we give a new proof of the following powerful result due to Miyamoto \cite{MIYA}.
\begin{theorem}[cf.~\mbox{\cite[Theorem~5]{MIYA}}]
Let $q\equiv 2\ (\mathrm{mod}\ 4)$ be an integer, and assume that there exists a symmetric conference matrix $C\in M_{q}(\mathbb{C})$, and a real Hadamard matrix $H\in M_{q-2}(\mathbb{C})$. Then the matrix
\[A_{4(q-1)}=\left[\begin{array}{ccc}
I_{q}+C & I_{q}-C & T\\
I_{q}-C & I_{q}+C & T\\
T^T & T^T & D \\
\end{array}\right]
\]
is a real Hadamard matrix of order $4(q-1)$, where $u,v\in\{\pm1\}^{q-2}$,
\[C=\left[\begin{array}{ccc}0 & 1 & u^T\\
1 & 0 & v^T\\
u & v & Q\\
\end{array}\right],\quad T=\left[\begin{array}{cc}H & -H\\ U & U\end{array}\right],\quad D=\left[\begin{array}{cc} QR-I_{q-2} & QR+I_{q-2}\\ QR+I_{q-2} & QR-I_{q-2}\end{array}\right]\]
 with $Q\in M_{q-2}(\mathbb{C})$, $U=\left[\begin{smallmatrix}u^T\\ v^T\end{smallmatrix}\right]\in M_{2\times (q-2)}(\mathbb{C})$, and $R=\mathrm{diag}(u^T\circ v^T)\in M_{q-2}(\mathbb{C})$.
\end{theorem}
Here $\circ$ denotes the entrywise product of two matrices of the same size.
\begin{proof}
We set $r=2q-4$, $n=4(q-1)$, $X=I_q+C$, $Y=I_q-C$, and $P=\left[\begin{smallmatrix}0&1\\ 1&0\end{smallmatrix}\right]$. Evidently, all entries of $A_{4(q-1)}$ are $\pm1$. The rows of $T$ are pairwise orthogonal, since $H$ is a Hadamard matrix, and $UU^T=(q-2)I_2$. In particular, $TT^T=2(q-2)I_q$. We use Lemma~\ref{l1} to prove that $A_{4(q-1)}$ is a real Hadamard matrix.

First, $(X-Y)(X-Y)^T=4CC^T=4(q-1)I_q$, so \eqref{eq3} holds. Secondly, $(X+Y)(X+Y)^T=4I_q$, therefore \eqref{eq2} also holds.

Next, observe that from the block partition of $CC^T=(q-1)I_q$, we have $u^TQ=-v^T$ and $v^TQ=-u^T$, hence $UQ=-PU=-UR$, and as a result $U(QR)^T=(UR)Q=P(UQ)=-P^2U=-U$. Using this, it is straightforward to verify that $TD^T=-2T$, and hence $(X+Y)T+TD^T=2T-2T=0$, therefore \eqref{eq4} is satisfied.

It remains to show \eqref{eq1}. Once again, from the blocks of $CC^T=(q-1)I_q$, we see that $U^TU+QQ^T=(q-1)I_{q-2}$. Using this and the projections $p_1$ and $p_{-1}$ from Section~\ref{sec1}, we have $D=p_1\otimes 2QR-p_{-1}\otimes 2I_{q-2}$, and hence
\begin{align*}
2T^TT+DD^T&=p_1\otimes 4U^TU+p_{-1}\otimes 4(q-2)I_{q-2}+p_1\otimes 4QQ^T+p_{-1}\otimes 4I_{q-2}\\
&=p_1\otimes 4(q-1)I_{q-2}+p_{-1}\otimes 4(q-1)I_{q-2}=4(q-1)I_{r}.\qedhere
\end{align*}
\end{proof}
It would be interesting to see constructions of Hadamard matrices of order $4k$ for $k\equiv 3\ (\mathrm{mod}\ 4)$, since the smallest outstanding orders are all of this form \cite{recent}.
\section*{Acknowledgements and Statement of AI use}
The author gratefully acknowledges subsidized access to OpenAI's ChatGPT (GPT-6.2 Astra), which was used during early stages of this research. This research was supported in part by JSPS KAKENHI Grant Number 24K06829.
\section{Appendix}
We provide the list of coefficients of the monic polynomial $h(\varrho)$, cf.~\eqref{hr}.\small
\begin{verbatim}
[1, -18, -287, 4793, 30506, -462343, -1765695, 21854446, 67018133,
-581863162, -1694527259, 9384342915, 28098547098, -96312139083,
-310549759083, 641827335879, 2337733029502, -2718446713055, -12123098520699,
 6475598570266, 43076063760661, -3275044383305, -101880362968436,
-27831958230489, 149840323846450, 83067743755749, -117275724654727,
-95100095463681, 29473524961322, 36785799514176, 4736200639673]
\end{verbatim}

\normalsize
\begin{thebibliography}{10}
\bibitem{TBAN} \textsc{T. Banica, J. Bichon, J.-M. Schlenker}: Representations of quantum permutation algebras. \textit{J. Funct. Anal.} \textbf{257}, 2864--2910 (2009).
\bibitem{RNB} \textsc{D. Bisch, R. Nicoar\u{a}}: Invariants of subfactors associated to Petrescu's Hadamard matrices of order $7$, \textit{preprint} arXiv:2611.25638v2 [math.OA] (2026).
\bibitem{BJ} \textsc{G. Bj\"orck}: Functions of modulus one on $\mathbb{Z}_p$, whose Fourier transform have constant modulus, and `cyclic $n$-roots'. In J.S. Byrnes and J.F. Byrnes (Eds.), Recent Advances in Fourier Analysis and Its Applications, NATO ASI Series \textbf{315}, pp. 131--140, Springer, Dordrecht (1990).
\bibitem{magma} \textsc{W. Bosma, J. Cannon, and C. Playoust}: The Magma algebra system. I. The user language, \textit{J. Symbolic Comput.} \textbf{24}, 235--265 (1997).
\bibitem{CRC} \textsc{C.J. Colbourn, J.H. Dinitz}: Handbook of Combinatorial Designs (2nd ed.), Champman \& Hall/CRC (2007).
\bibitem{DJ} \textsc{P. de la Harpe, V.F.R. Jones}: Paires de sous-alg\`ebres semi-simples et graphes fortement r\'eguliers, \textit{C. R. Acad. Sci. Paris} \textbf{311} (S\'erie I), 147--150 (1990).
\bibitem{recent} \textsc{R. Egan, I.S. Kotsireas, S. London, P. \'O Cath\'ain}: Recent progress in the construction of Hadamard matrices, \textit{preprint} arXiv:2610.27175v2 [math.CO] (2026).
\bibitem{UH} \textsc{U. Haagerup}: Orthogonal maximal abelian $\ast$-subalgebras of the $5\times 5$ matrices and cyclic $n$-roots, Operator algebras and quantum field theory (International Press, Cambridge, MA) 296--322 (1996).
\bibitem{J} \textsc{V.F.R. Jones}: Index for subfactors, \textit{Invent. Math} \textbf{72}, 1--25 (1983).
\bibitem{K62} \textsc{B.R. Karlsson}: Two-parameter complex Hadamard matrices for $N=6$, \textit{J. Math. Phys.} \textbf{50}, 082104 (2009).
\bibitem{LAKATOS} \textsc{P. Lakatos, L. Losonczi}: Polynomials with all zeros on the unit circle, \textit{Acta Math. Hungar.}, \textbf{125}, 341--356 (2009).
\bibitem{MIYA} \textsc{M. Miyamoto}: A construction of Hadamard matrices, \textit{J. Combin. Theory Ser. A} \textbf{57}, 86--108 (1991).
\bibitem{MW} \textsc{A. Munemasa, Y. Watatani}: Orthogonal pairs of $\ast$-subalgebras and association schemes, \textit{C. R. Acad. Sci. Paris, S\'e. I} \textbf{314}, 329--331 (1992).
\bibitem{RN} \textsc{R. Nicoar\u{a}}: A finiteness result for commuting squares of matrix algebras, \textit{J. Operator Theory} \textbf{55}, 101--116 (2006).
\bibitem{PAT} \textsc{P.R.J. \"Osterg\aa{}rd, T. Valtonen}: Equivalence of complex Hadamard matrices, \textit{J. Algebraic Combin.} \textbf{64}, article no. 20 (2026).
\bibitem{MP} \textsc{M. Petrescu}: Existence of continuous families of complex Hadamard matrices of certain prime dimensions and related results, PhD Thesis, University of California,
Los Angeles, (1997).
\bibitem{POPA} \textsc{S. Popa}: Orthogonal pairs of $\ast$-subalgebras in finite von Neumann algebras, \textit{J. Operator Theory} {\textbf 2}, 253--268 (1983).
\bibitem{SZOL} \textsc{F. Sz\"oll\H{o}si}: Complex Hadamard matrices of order $6$: a four-parameter family, \textit{J. London Math. Soc.} \textbf{85}, 616--632 (2012).
\bibitem{EXOTIC} \textsc{F. Sz\"oll\H{o}si}: Exotic complex Hadamard matrices and their equivalence, \emph{Cryptogr. Commun.} \textbf{2}, 187--198 (2010).
\bibitem{BH19} \textsc{F. Sz\"oll\H{o}si}: Petresecu's construction revisited, \textit{Australas. J. Combin.} \textbf{55}, 31--34 (2013).
\bibitem{TZ} \textsc{W. Tadej, K. \.Zyczkowski}: A concise guide to complex Hadamard matrices, \textit{Open Syst. Inf. Dyn.} \textbf{13}, 133--177 (2006).
\end{thebibliography}
\end{document}